\documentclass[12pt]{amsart}
\usepackage{chicago}
\usepackage{pifont,txfonts,stmaryrd,nath}
\begin{document}
\title{Notes on Discussive Logic}
\author{Marcus Kracht}
\address{Hungarian Resaerch Centre for Linguitics \\
Becz\'ur u. 33, 1068 Budapest, Hungarian \\
\texttt{marcus.kracht@uni-bielefeld.de}}
\begin{abstract}
In a famous paper on what is now known as paraconsistent logic, 
Ja\'skowski introduces \textit{discussive logic} as an example 
of such a logic. 
In this note I wish to examine this logic, 
and show that it underperforms. I proceed to a classical 
reconstruction which I claim to be preferrable over 
Ja\'skowski's own formalization of the idea.
\end{abstract}
\maketitle
\section{Introduction}
In his \cite{jaskowski:discussive} introduces discussive logic, 
or rather: \textit{discursive systems} (see also \cite{ciuciura:negations}). 
The idea is that while 
we may uphold with some plausibility that a single person enjoys 
consistent beliefs the same is certainly not the case for the 
beliefs of several people if grouped together. For it might 
happen that $a$ believes $P$ while $b$ believes $\text{not }P$, 
and so the sum of the beliefs of $a$ and $b$ is inconsistent. 
Ja\'skowski has this to say on the matter: {\textquotedblleft}To 
bring out the nature of the theses of such a system it would be 
proper to precede each thesis by the reservation: {\textquotedblleft}in 
accordance with the opinion of one of the participants in the 
discourse{\textquotedblright} or {\textquotedblleft}for a certain 
admissible meaning of the terms used{\textquotedblright}.{\textquotedblright}
Ja\'skowski then proceeds with a particular implementation of this 
idea. Instead of ordinary implication --- which assumes constancy 
of speakers --- he proposes the following \textit{discussive 
implication}:
\begin{equation}
p \Diamondright q := (\Diamond p) \rightarrow q
\end{equation}
He suggests the following paraphrases: \textit{if anyone states that 
$p$ then $q$} or \textit{if, for a certain admissible meaning 
of the terms, $p$, then $q$}. Modus Ponens is valid in the 
form $\varphi, \varphi \Diamondright \chi / \chi$. 
In addition, he defines discussive equivalence as 
\begin{equation}
p \leftrightarrowtriangle q := ((\Diamond p) \rightarrow q)
   \wedge ((\Diamond q) \rightarrow (\Diamond p))
\end{equation}
Modus Ponens may be applied both ways: $\varphi, \varphi 
\leftrightarrowtriangle \chi / \chi$ as well as 
$\chi, \varphi \leftrightarrowtriangle \chi / \varphi$.
It is not clear why this connective in this asymmetrical way 
rather than as a simply conjunction of $p \Diamondright q$ 
and $q \Diamondright p$. 

The system is then defined on the basis of functors 
$\wedge$, $\neg$, $\vee$ as well as $\Diamondright$ and 
$\leftrightarrowtriangle$. Ja\'skowski does not state 
this explicitly, but he uses \textsf{S5} for $\Diamond$. 
So, effectively, he offers a classical reconstruction by 
providing a translation into \textsf{S5} 
(see \cite{ciuciura:nonadjunctive}). 

\section{Criticism}

Ja\'skowski shows that the following is not a theorem of 
discussive logic: 
\begin{equation}
p \Diamondright (q \Diamondright (p \wedge q))
\end{equation}
For on the basis of someone saying $p$ and someone saying 
$q$ we cannot infer $p \wedge q$ because the people might not 
be the same. 

Crucially, the logic is not made to specify who is saying 
something. It is hiding the authorship in much the same way 
as linear implication is hiding the time parameter. However, 
we may note that despite this there are principles that appear 
to be valid. Suppose that $n$ people are having a debate. 
Then by the pigeonhole principle, for any set of $n+1$ 
propositions two of them must have the same author. So, 
the number of participants being $n$ the following is 
valid ($\Diamondright$ is treated as right assocative): 
\begin{equation}
p_0 \Diamondright p_1 \Diamondright p_2 
\Diamondright \cdots p_n \Diamondright \left(\bigvee_{i < j < n+1}
p_i \wedge p_j\right)
\end{equation}
Now, it is possible to obtain if we assumed that the logic 
of $\Diamond$ was $\mathsf{S5}_n$, the strengthening of \textsf{S5} 
saying that there are up to $n$ worlds.

Yet, it is clear that discussive logic does not place a bound on 
the number of speakers. Hence, it underperforms in its capacity 
to reason with other people's beliefs.

\section{Alternative}

I present here a different logic that picks up a theme already 
present in Ja\'skowksi's own motivation. In \cite{kracht:using} 
I presented a logic that allows for people to associate different 
meanings to propositions. Accordingly, we introduce a symbol 
$i$ for each participant and an operator $\lAngle i\rAngle$. 
The interpretation of $\lAngle i\rAngle \varphi$ is something 
like this: \textit{according to the interpretation by $i$ of the 
nonlogical symbols, $\varphi$}. 
The example was the sentence /\texttt{There are nine planets.}/
which is false according to the interpretation of astronomists, 
but true for many laypeople. 

However, in the calculus the difference between a different 
understanding of the symbols and different beliefs are blurred.  
I can be aware of the new definition of the word planet and 
yet fail to believe that there are less than nine planets.
On the other hand, the interpretation allows us to maintain 
that each participant is communicating factual knowledge while 
contradicting the others.

The logic is different in character in that it allows to specify 
the authors. In fact, the classical connectives do not involve an 
implicit change authorship as does $\Diamondright$. Given a fixed 
finite set $I$ of interlocutors, it is possible to specify the 
discussive connectives: 
\begin{equation}
p \Diamondright q := (\bigvee_{i \in I} \lAngle i \rAngle p) 
   \rightarrow q
\end{equation} 
This in turn is based on the equivalence
\begin{equation}
\Diamond p \leftrightarrow \bigvee_{i \in I} \lAngle i \rAngle p
\end{equation}
\bibliographystyle{chicago}
\bibliography{alles,book}

\begin{thebibliography}{}

\bibitem[\protect\citeauthoryear{Ciuciura}{Ciuciura}{2008}]{ciuciura:negations}
Ciuciura, J. (2008).
\newblock Negations in the adjunctive discursive logic.
\newblock {\em Bullection of Section of Logic\/}~{\em 37(3-4)}, 143--160.

\bibitem[\protect\citeauthoryear{Ciuciura}{Ciuciura}{2013}]{ciuciura:nonadjunctive}
Ciuciura, J. (2013).
\newblock Non-adjunctive discursive logic.
\newblock {\em Bulletin of the Section of Logic\/}~{\em 42}, 169--181.

\bibitem[\protect\citeauthoryear{Ja\'skowski}{Ja\'skowski}{1969}]{jaskowski:discussive}
Ja\'skowski, S. (1969).
\newblock Propositional calculus for contradictory deductive systems.
\newblock {\em Studia Logica\/}~{\em 24}, 143--160.

\bibitem[\protect\citeauthoryear{Kracht}{Kracht}{2015}]{kracht:using}
Kracht, M. (2015).
\newblock Using {E}ach {O}ther's {W}ords.
\newblock In A.~Koslow and A.~Buchsbaum (Eds.), {\em The {R}oad to {U}niversal
  {L}ogic}, pp.\  241--249. Basel: Birkh{\"a}user.

\end{thebibliography}
\end{document}